\documentclass[11pt,reqno]{amsart}
\usepackage{booktabs,tabularx}
\usepackage[a4paper,margin=26mm]{geometry}
\usepackage{mathtools,amssymb,tikz,booktabs}
\usepackage[hidelinks]{hyperref}
\usepackage[T1]{fontenc}
\usepackage{lmodern}
\usepackage{amsmath,amssymb,amsthm}
\usepackage{enumitem}
\usepackage[hidelinks]{hyperref}
\newtheorem{proposition}{Proposition}[section]
\numberwithin{equation}{section}
\newcommand{\Fp}{\mathbb F_p}
\newcommand{\Tr}{T_r(V)}
\newcommand{\Lie}[2]{[#1,#2]_{\mathrm L}}
\newtheorem{theorem}{Theorem}
\newtheorem{definition}[theorem]{Definition}
\newtheorem{lemma}[theorem]{Lemma}
\newtheorem{corollary}[theorem]{Corollary}
\theoremstyle{definition}

\newcommand{\cpt}{\operatorname{cc}}

\numberwithin{equation}{section}
\title{Components and Diameters\\ of Generalized Generating Graphs}
\author{Andrea Lucchini}
\address{Universit\`a di Padova, Dipartimento di Matematica ``Tullio Levi-Civita'', Italy}
\email{lucchini@math.unipd.it}
\author{Tony Newton}
\address{Newton Astro Labs, United Kingdom}
\email{tony.newton79@gmail.com}
\begin{document}
\begin{abstract}
For a finite group $G$ and a subgroup $H\leq G$, let
$\Delta_G(H)$ be obtained by deleting the isolated vertices
from the graph on $G$ in which distinct elements $x,y$ are
adjacent if and only if $H\leq\langle x,y\rangle$.
We prove that, for every prime $p$ and every integer $t\geq1$,
there exist a finite $p$-group $G$ of nilpotency class at most
three and a central subgroup $H\cong C_p^2$ such that
$\Delta_G(H)$ has exactly $t$ connected components, each
complete $(p+1)$-partite.
For every prime $p\geq5$ and every integer $d\geq1$, we also
construct a finite $p$-group $G$ of class at most four and a
central subgroup $H$ such that $\Delta_G(H)$ is connected
with diameter $d$.
More generally, for $p\geq5$, a class-four construction
realizes graph expansions obtained from an arbitrary finite
simple graph on at least two vertices with no isolated
vertices: each edge is replaced by a clique on $p+1$ vertices,
and each resulting vertex is then replaced by an independent
set of a common size.
These results answer two questions of proposed by the first author in a previews paper.
\end{abstract}
\maketitle
\thispagestyle{plain}
\section{Introduction}

Generating sets of groups have long been a source of interesting and
often surprising results. In recent years the \emph{generating graph}
has provided a combinatorial framework for studying generation, and a
number of structural results have emerged. In \cite{Lucchini} this graph was
generalized as follows.

\begin{definition}\label{def:main}
	Let $G$ be a finite group and $H\le G$. The graph $\Gamma_G(H)$ has
	the elements of $G$ as vertices, and two distinct vertices $x$ and $y$
	are adjacent if and only if
	\begin{equation}\label{eq:adj}
		x\neq y, \qquad H\le\langle x,y\rangle .
	\end{equation}
	We write $\Delta_G(H)$ for the subgraph of $\Gamma_G(H)$ induced on
	the non-isolated vertices, and $\operatorname{cc}(\Delta_G(H))$ for
	its number of connected components.
\end{definition}

For $H=G$ one recovers the classical generating graph $\Gamma(G)$ and
the graph $\Delta(G)$ obtained by removing its isolated vertices. For
$G$ a non-abelian simple group the only isolated vertex of $\Gamma(G)$
is the identity, and $\Delta(G)$ is connected of diameter two and,
when $|G|$ is large enough, Hamiltonian. These properties are
known to extend, in weaker form, to larger classes of groups: for
instance $\Delta(G)$ is connected of diameter at most three for every
finite soluble group, and the connectivity of $\Gamma(G)$ for nilpotent
groups is well understood \cite{HarperLucchini}. For a non-trivial finite $p$-group $G$
the classical situation is very rigid: if $G$ is cyclic then
$\Gamma(G)=\Delta(G)$ is a join of an edgeless graph and a complete
graph; if $G$ is non-cyclic and two-generated then $\Delta(G)$ is a
regular complete $(p+1)$-partite graph; and if $d(G)>2$ then
$\Delta(G)$ is empty. In particular, $\Delta(G)$ is connected, with
clique number equal to chromatic number, for every $p$-group $G$ with
$\Delta(G)$ non-empty.

When $H<G$ this rigidity disappears. Examples in \cite{Lucchini} show that
$\Delta_G(H)$ can fail to be regular, Eulerian or Hamiltonian, can
have diameter greater than two, can have clique number different from
chromatic number, and can be disconnected. Two natural questions were
left open there: whether every positive integer occurs as the number
of connected components of some $\Delta_G(H)$ with $G$ a finite
$p$-group (the construction in \cite{Lucchini} only gives $2^s$ components, for
nilpotent groups which are not $p$-groups), and whether every positive
integer occurs as the diameter of a connected $\Delta_G(H)$ with $G$ a
finite $p$-group. The purpose of this paper is to answer both
questions.

\begin{theorem}\label{thm:components}
	For every prime $p$ and integer $t\ge1$, there exist a finite $p$-group $G$ of nilpotency class at most three and $H\le Z(G)$, with $H\cong C_p^2$, such that $\cpt(\Delta_G(H))=t$. Every component is complete multipartite with $p+1$ parts.
\end{theorem}
\begin{theorem}\label{thm:diam}
	For every prime $p\ge5$ and integer $d\ge1$, there exist a finite $p$-group $G$ of nilpotency class at most four and $H\le Z(G)$ such that $\Delta_G(H)$ is connected and has diameter $d$. If $d\ge2$, one may take $H\cong C_p^3$.
\end{theorem}

Both proofs use a common construction of finite $p$-groups
from truncated tensor algebras. By imposing suitable linear
relations in the highest degree, we obtain an explicit
criterion for two elements to generate a subgroup containing
$H$. In the cubic construction, this criterion yields the
decomposition into complete multipartite components required
for Theorem \ref{thm:components}. The quartic construction leads to a more general
graph realization theorem: a prescribed graph is transformed
by replacing its edges with cliques and then replacing the
resulting vertices with independent sets. Taking the initial
graph to be a path gives the connected diameters $d\geq2$
in Theorem \ref{thm:diam}. Section \ref{trunc} develops the common algebraic framework,
Section \ref{cubic} proves Theorem \ref{thm:components}, and Sections \ref{quartic} and \ref{condiam} establish
the graph realization theorem and its application to diameters.

\section{Truncated tensor groups}\label{trunc}

The constructions in Sections \ref{cubic} and \ref{quartic} use the same group-theoretic
framework. We start with a truncated tensor algebra and impose linear
relations only in its highest degree. This leaves all lower-degree
components unchanged and allows the chosen relations to be transferred
to central group commutators. The following proposition records the
properties needed in both constructions.

Let $p$ be a prime, $\mathbb K=\Fp$ the field with $p$ elements,
and let $V$ be an $n$-dimensional $\mathbb K$-vector space with
ordered basis $e_1,\ldots,e_n$. For every positive integer $j$,
consider the tensor product
\[
V^{\otimes j}:=\underbrace{V\otimes\cdots\otimes V}_{j}.
\]
For $r\in\{3,4\}$, put
\[
\Tr=\bigoplus_{j=1}^{r}V^{\otimes j}.
\]
This is an associative algebra without identity: multiplication is
concatenation of tensors, with every product of total degree greater
than $r$ set equal to zero. We write $uv$ for concatenation and
$\Lie{u}{v}=uv-vu$ for the associated Lie bracket.

Fix a subspace $J\leq V^{\otimes r}$. Since
$\Tr J=J\Tr=0$, the subspace $J$ is a two-sided ideal. Thus
\[
A=\Tr/J=\bigoplus_{j=1}^{r}A_j,
\qquad
A_j=
\begin{cases}
	V^{\otimes j},&1\leq j<r,\\
	V^{\otimes r}/J,&j=r.
\end{cases}
\]
For each $X\in A$, write $X=X_1+\cdots+X_r$, where $X_j\in A_j$.
For $1\leq s\leq r$, write
$A_{\geq s}=\bigoplus_{j=s}^{r}A_j$, and set $A_{\geq s}=0$ for
$s>r$. Throughout, products and powers in $A$ refer to the
associative multiplication induced by tensor concatenation; Lie
brackets are always denoted by $[\,\cdot,\cdot\,]_{\mathrm L}$.
In particular, $A^m$ denotes the subspace spanned by all products
of $m$ elements of $A$. Since multiplication adds tensor degrees,
\[
A_{\geq s}A_{\geq t}\subseteq A_{\geq s+t},
\qquad A^{r+1}=0.
\]
An overbar on a tensor of degree $r$ denotes its image modulo $J$.

\begin{proposition}\label{prop:tensor}
	For every choice of $p,V,r$ and $J$ as above, there exists a finite
	$p$-group $G=G(V,r,J)$ whose elements are uniquely parametrized as
	$1+X$, with $X\in A$, and which has the following properties.
	\begin{enumerate}[label=\textup{(\roman*)},leftmargin=*,itemsep=0.7em]
		\item\label{item:layers}
		The sets $G_s=1+A_{\geq s}$ form a normal filtration
		\[
		G=G_1\geq G_2\geq\cdots\geq G_r\geq G_{r+1}=1.
		\]
		For each $1\leq s\leq r$, the map
		\[
		\pi_s:G_s\longrightarrow(A_s,+),\qquad
		\pi_s(1+X)=X_s,
		\]
		is a surjective group homomorphism with kernel $G_{s+1}$.
		Hence it induces an isomorphism $G_s/G_{s+1}\cong(A_s,+)$.
		Consequently, if
		\[
		D=\sum_{j=1}^{r}n^j-\dim_{\mathbb K} J,
		\]
		then $|G|=p^D$. In particular,
		\[
		\rho:=\pi_1:G\longrightarrow(V,+)
		\]
		is a surjective homomorphism with kernel $G_2$, and each of its
		fibres has size $p^{D-n}$.
		
		\item\label{item:comm}
		Use the convention $[x,y]=xyx^{-1}y^{-1}$. Then
		$[G_s,G_t]\leq G_{s+t}$ for all $s,t\geq1$, where $G_j=1$ for
		$j>r$. More precisely, if $s+t\leq r$, $x=1+X\in G_s$ and
		$y=1+Y\in G_t$, then
		\begin{equation}\label{eq:leading}
			[x,y]\equiv 1+\Lie{X_s}{Y_t}\pmod{G_{s+t+1}},
		\end{equation}
		where $X_s$ and $Y_t$ are the indicated homogeneous components,
		and the bracket on the right is computed in $A$.
		In particular, $G$ has nilpotency class at most $r$.
		Every iterated group commutator with $r$ entries is exactly $1$
		plus the image modulo $J$ of the corresponding Lie commutator
		in their degree-one components.
		
		\item\label{item:central}
		The map $A_r\longrightarrow G_r$, $w\longmapsto1+w$, is an
		isomorphism from the additive group of $A_r$ onto a central
		elementary abelian subgroup of $G$. In particular, every
		$\mathbb K$-subspace $W\leq A_r$ gives a subgroup
		\[
		H=1+W\leq Z(G),\qquad H\cong C_p^{\,\dim_{\mathbb K} W}.
		\]
		More generally, $G_s$ is elementary abelian whenever $2s>r$.
		
		\item\label{item:powers}
		For every $X\in A$ and integer $a\geq1$,
		\begin{equation}\label{eq:powers}
			(1+X)^{p^a}=1+X^{p^a}.
		\end{equation}
		Thus the exponent of $G$ divides $p^a$ whenever $p^a>r$.
		In particular, it divides $p$ when $p>r$, and it divides $p^2$
		when $r=3$ and $p\in\{2,3\}$.
	\end{enumerate}
\end{proposition}

\begin{proof}
	Adjoin an identity to $A$ and define
	\begin{equation}\label{eq:product}
		G=1+A,\qquad
		(1+X)(1+Y)=1+X+Y+XY.
	\end{equation}
	Associativity follows from that of the algebra. Since $A^{r+1}=0$,
	every $1+X$ is invertible, with
	\[
	(1+X)^{-1}=1-X+X^2-\cdots+(-1)^rX^r.
	\]
	Hence $G$ is a group. Its underlying set is in bijection with $A$,
	so $|G|=p^{\dim_{\mathbb K} A}=p^D$; in particular, it is a finite $p$-group.
	This is the standard algebra-group construction (cf.~[5]).
	
	Each $A_{\geq s}$ is a two-sided ideal, so $G_s$ is a normal
	subgroup of $G$. If $X,Y\in A_{\geq s}$, then
	$XY\in A_{\geq2s}\subseteq A_{\geq s+1}$. Therefore
	\[
	\pi_s\bigl((1+X)(1+Y)\bigr)
	=X_s+Y_s=\pi_s(1+X)+\pi_s(1+Y).
	\]
	Thus $\pi_s$ is a group homomorphism. It is surjective because
	$\pi_s(1+U)=U$ for every $U\in A_s$, and its kernel is
	$G_{s+1}$. This proves the quotient
	description in~\ref{item:layers}; the assertions about $\rho$
	and its fibres follow by taking $s=1$.
	
	For $x=1+X\in G_s$ and $y=1+Y\in G_t$, calculation in the algebra
	with identity gives
	\[
	[x,y]-1=(xy-yx)x^{-1}y^{-1}
	=(XY-YX)(1+X)^{-1}(1+Y)^{-1}.
	\]
	The factor $XY-YX$ belongs to $A_{\geq s+t}$, and its homogeneous
	component of degree $s+t$ is $\Lie{X_s}{Y_t}$. Both inverse
	factors have constant term $1$, so multiplication by them changes
	only terms of degree greater than $s+t$. This proves
	\eqref{eq:leading} and $[G_s,G_t]\leq G_{s+t}$.
	In particular, the lower central series satisfies
	$\gamma_s(G)\leq G_s$, so $\gamma_{r+1}(G)=1$.
	Repeated application of~\eqref{eq:leading} computes the leading
	term of any iterated commutator. For a commutator with $r$
	entries, there are no higher-degree terms, which gives the exact
	identity asserted in~\ref{item:comm}.
	
	Since $AA_r=A_rA=0$, the subgroup $G_r$ is central and its
	multiplication is addition in $A_r$. This proves the assertions
	about $G_r$ and $H$. If $2s>r$, then $A_{\geq s}^2=0$, so the
	same multiplication rule identifies $G_s$ with the additive group
	of $A_{\geq s}$.
	
	Finally, the binomial theorem applies to $1+X$ because $1$ and
	$X$ commute. In characteristic $p$, it gives $(1+X)^p=1+X^p$.
	Iteration proves~\eqref{eq:powers}. If $p^a>r$, then
	$X^{p^a}=0$, yielding the stated exponent bounds.
\end{proof}

We make explicit two consequences that will be used below.
For $r=3$ and arbitrary $x,y,z\in G$,
\begin{equation}\label{eq:cubic}
	[x,[y,z]]
	=1+\overline{\Lie{\rho(x)}{\Lie{\rho(y)}{\rho(z)}}}.
\end{equation}
For $r=4$ and arbitrary $x,y,z,w\in G$,
\begin{equation}\label{eq:quartic}
	[x,[y,[z,w]]]
	=1+\overline{\Lie{\rho(x)}{\Lie{\rho(y)}{\Lie{\rho(z)}{\rho(w)}}}}.
\end{equation}
Thus these commutators depend only on the degree-one projections
of their entries. This is what allows the tensor calculations in
the next two sections to determine the corresponding central
group commutators.

For the cubic construction, $G_2$ is elementary abelian for every
prime $p$. The power formula also makes the small-characteristic
cases explicit: if $x=1+X$ and $u=\rho(x)$, then
\[
\begin{array}{ll}
	p=2:&x^2\equiv1+u^2\pmod{G_3},\qquad x^4=1,\\[3pt]
	p=3:&x^3=1+\overline{u^3}.
\end{array}
\]
Here $u^2$ and $u^3$ denote tensor powers. For the quartic
construction we will take $p\geq5$, so every element of $G$ has
order dividing $p$.

In Section~3 we choose $r=3$ and relations that identify specified
cubic commutators; in Section~4 we choose $r=4$ and do the same
with quartic commutators. In each case a subspace $W\leq A_r$
then determines the central subgroup $H=1+W$ used to define the
generalized generating graph.

\section{Cubic commutators and arbitrary component counts}
\label{cubic}
In this section we prove Theorem~1. Fix a prime $p$ and an
integer $t\geq2$, the desired number of connected components
of $\Delta_G(H)$. The case $t=1$ will be dealt with separately
in the proof of the theorem below.
Put $\mathbb K=\mathbb F_p$, $m=t-1$ and $n=2m$, and
decompose the vector space $V=\mathbb K^n$ as
\[
V=\bigoplus_{i=1}^{m}V_i,\qquad
V_i=\operatorname{span}_{\mathbb K}\{u_i,v_i\},\qquad
u_i=e_{2i-1},\quad v_i=e_{2i}.
\]
We will use the construction of Section~2 with $r=3$.
For each $i$, define the tensors
\begin{equation}\label{eq:cubic-tensors}
	a_i=[u_i,[u_i,v_i]_{\mathrm L}]_{\mathrm L},\qquad
	b_i=[v_i,[u_i,v_i]_{\mathrm L}]_{\mathrm L}.
\end{equation}

The tensors $e_\alpha e_\beta e_\gamma$, with
$1\leq\alpha,\beta,\gamma\leq n$, form a basis of $V^{\otimes3}$.
Expanding the brackets gives
\[
\begin{aligned}
	a_i&=u_i^2v_i-2u_iv_iu_i+v_iu_i^2,\\
	b_i&=2v_iu_iv_i-v_i^2u_i-u_iv_i^2.
\end{aligned}
\]
To prove linear independence, suppose that
\[
\sum_{i=1}^{m}(\lambda_i a_i+\mu_i b_i)=0,
\qquad \lambda_i,\mu_i\in\mathbb K.
\]
For each $i$, the basis tensor $u_i^2v_i$ occurs only in $a_i$,
with coefficient $1$. Comparing its coefficient gives
$\lambda_i=0$. Similarly, $v_i^2u_i$ occurs only in $b_i$,
with coefficient $-1$, so $\mu_i=0$. Hence the $2m$ tensors
$a_1,b_1,\ldots,a_m,b_m$ are linearly independent.
This argument works in every characteristic, including
characteristic two.

Define
\begin{equation}\label{eq:cubic-relations}
	J=\operatorname{span}_{\mathbb K}
	\{a_i-a_1,\ b_i-b_1:2\leq i\leq m\},
	\qquad A=T_3(V)/J.
\end{equation}
For $m=1$, the displayed spanning set is empty and $J=0$.
An overbar denotes reduction modulo $J$. Put
\[
W=\operatorname{span}_{\mathbb K}\{\overline{a_1},\overline{b_1}\}
\leq A_3,\qquad
G=1+A,\qquad H=1+W.
\]
The independence just proved implies that the $2(m-1)$ generators
of $J$ in~\eqref{eq:cubic-relations} are independent: comparing
the coefficients of $a_i,b_i$ for $i\geq2$ in a relation forces
all its coefficients to vanish. The same comparison shows that
$J\cap\operatorname{span}_{\mathbb K}\{a_1,b_1\}=0$.
Thus $\dim_{\mathbb K}J=2(m-1)$ and $\dim_{\mathbb K}W=2$.
By Section~\ref{trunc}, $H\leq Z(G)$ and $H\cong C_p^2$.

We retain the filtration $G_s=1+A_{\geq s}$ and the map
$\rho:G\to(V,+)$ from Section~\ref{trunc}. In particular, $G_2$ is
elementary abelian, $G_3$ is central, and the map $1+Z\mapsto Z$
identifies $G_3$ with the additive group of $A_3$.
The next lemma identifies the two-dimensional subspaces of $V$
whose cubic commutators give precisely $W$.

\begin{lemma}\label{lem:cubic-plane-criterion}
	Let $u,v\in V$ be linearly independent. The images modulo $J$ of
	\[
	[u,[u,v]_{\mathrm L}]_{\mathrm L}
	\quad\text{and}\quad
	[v,[u,v]_{\mathrm L}]_{\mathrm L}
	\]
	span $W$ if and only if
	$\operatorname{span}_{\mathbb K}\{u,v\}=V_i$ for some
	$1\leq i\leq m$.
\end{lemma}

\begin{proof}
	Let $q:V^{\otimes3}\longrightarrow V^{\otimes3}/J$ be the
	quotient map, and put
	\[
	S=\operatorname{span}_{\mathbb K}
	\{a_i,b_i:1\leq i\leq m\}.
	\]
	The definitions of $J$ and $W$ give
	\[
	q^{-1}(W)
	=J+\operatorname{span}_{\mathbb K}\{a_1,b_1\}
	=S.
	\]
	
	The decomposition $V=\bigoplus_{i=1}^{m}V_i$ induces the
	direct-sum decomposition
	\[
	V^{\otimes3}
	=\bigoplus_{i,j,\ell=1}^{m}
	V_i\otimes V_j\otimes V_\ell.
	\]
	Since $a_i,b_i\in V_i^{\otimes3}$, we have
	$S\subseteq\bigoplus_{i=1}^{m}V_i^{\otimes3}$.
	Consequently, the projection of any element of $S$ onto
	$V_i\otimes V_j\otimes V_\ell$ is zero unless $i=j=\ell$.
	
	Suppose first that the images of
	\[
	f=[u,[u,v]_{\mathrm L}]_{\mathrm L},
	\qquad
	g=[v,[u,v]_{\mathrm L}]_{\mathrm L}
	\]
	span $W$. Then $f,g\in S$. Write
	\[
	u=\sum_{i=1}^{m}u^{(i)},\qquad
	v=\sum_{i=1}^{m}v^{(i)},\qquad
	u^{(i)},v^{(i)}\in V_i.
	\]
	The projections of $f$ and $g$ onto $V_i^{\otimes3}$ are,
	respectively,
	\[
	[u^{(i)},[u^{(i)},v^{(i)}]_{\mathrm L}]_{\mathrm L}
	\quad\text{and}\quad
	[v^{(i)},[u^{(i)},v^{(i)}]_{\mathrm L}]_{\mathrm L}.
	\]
	If $u^{(i)}$ and $v^{(i)}$ were linearly dependent for every $i$,
	all these projections would vanish. Since $f,g\in S$, this would
	give $f=g=0$, contradicting the assumption that their images
	span the two-dimensional space $W$.
	Thus there is an index $i$ for which $u^{(i)},v^{(i)}$ are
	linearly independent, and hence form a basis of $V_i$.
	
	Fix this index $i$ and let $j\neq i$. As $f\in S$, its
	projection onto $V_i\otimes V_i\otimes V_j$ is zero.
	Using $f=u^2v-2uvu+vu^2$, we obtain
	\[0={}u^{(i)}\otimes u^{(i)}\otimes v^{(j)}
		-2u^{(i)}\otimes v^{(i)}\otimes u^{(j)}
		+v^{(i)}\otimes u^{(i)}\otimes u^{(j)}.\]
	Consider this equality in $(V_i\otimes V_i)\otimes V_j$,
	using the tensor basis of $V_i\otimes V_i$ obtained from the
	ordered basis $u^{(i)},v^{(i)}$ of $V_i$.
	The coefficients in $V_j$ of $u^{(i)}\otimes u^{(i)}$ and
	$v^{(i)}\otimes u^{(i)}$ are $v^{(j)}$ and $u^{(j)}$,
	respectively. Both must therefore be zero.
	This conclusion also holds in characteristic two.
	As $j\neq i$ was arbitrary, we have $u,v\in V_i$.
	Their linear independence now gives
	$\operatorname{span}_{\mathbb K}\{u,v\}=V_i$.
	
	Conversely, suppose that $u,v$ form a basis of $V_i$. Write
	\[
	u=\alpha u_i+\beta v_i,\qquad
	v=\gamma u_i+\delta v_i,
	\qquad
	\Delta=\alpha\delta-\beta\gamma\neq0.
	\]
	Then $[u,v]_{\mathrm L}=\Delta[u_i,v_i]_{\mathrm L}$, and hence
	\[
	\begin{aligned}
		[u,[u,v]_{\mathrm L}]_{\mathrm L}
		&=\Delta(\alpha a_i+\beta b_i),\\
		[v,[u,v]_{\mathrm L}]_{\mathrm L}
		&=\Delta(\gamma a_i+\delta b_i).
	\end{aligned}
	\]
	The coefficient matrix has determinant $\Delta^3\neq0$, so
	these two tensors span the same subspace as $a_i,b_i$.
	Finally, the defining relations in $J$ give
	$q(a_i)=q(a_1)$ and $q(b_i)=q(b_1)$, whose span is $W$.
	Thus the images of the two tensors span $W$, as required.
\end{proof}

We now translate this tensor criterion into a criterion for two
elements of $G$ to generate a subgroup containing $H$.

\begin{lemma}\label{lem:cubic-adjacency}
	Let $x,y\in G$ be distinct. Then $H\leq\langle x,y\rangle$ if
	and only if one of the following holds:
	\begin{enumerate}[label=\textup{(\roman*)},leftmargin=*]
		\item $\rho(x),\rho(y)$ form a basis of $V_i$ for some
		$1\leq i\leq m$;
		\item $x=1+w_1$ and $y=1+w_2$, where $w_1,w_2$ form a
		basis of $W$.
	\end{enumerate}
\end{lemma}

\begin{proof}
	Put
	\[
	K=\langle x,y\rangle,\qquad
	u=\rho(x),\quad v=\rho(y),\qquad
	c=[x,y],\quad a=[x,c],\quad b=[y,c].
	\]
	The commutator formulas from Section~\ref{trunc} give $c\in G_2$ and
	$a,b\in G_3$. Thus $a,b$ are central, and $c,a,b$ all have
	order dividing $p$ because $G_2$ is elementary abelian.
	The subgroup $N=\langle c,a,b\rangle$ is abelian and normal
	in $K$: conjugation by $x$ and $y$ fixes $a,b$ and sends $c$
	to $ac$ and $bc$, respectively. Since $K/N$ is abelian,
	every element of $K$ can be written as
	\begin{equation}\label{eq:cubic-collected}
		x^iy^jc^\ell a^hb^k,
		\qquad i,j,\ell,h,k\in\mathbb Z.
	\end{equation}
	Only the existence of this expression will be needed.

	For the arguments in characteristic three, we use the symmetric
	algebra of $V$. To define it, let
	\[
	T(V)=\bigoplus_{j\geq0}V^{\otimes j},\qquad
	V^{\otimes0}=\mathbb K,
	\]
	be the full tensor algebra, with concatenation as multiplication.
	Let $I$ be the two-sided ideal of $T(V)$ generated by all
	$v\otimes w-w\otimes v$, with $v,w\in V$. The symmetric
	algebra is the commutative graded algebra
	\[
	\operatorname{Sym}(V)=T(V)/I.
	\]
	We write $\operatorname{Sym}^3(V)$ for its homogeneous component
	of degree three. Choosing a basis $f_1,\ldots,f_n$ of $V$
	identifies $\operatorname{Sym}(V)$ with the polynomial algebra
	$\mathbb K[f_1,\ldots,f_n]$. In particular, the monomials
	$f_i f_j f_\ell$, with $1\leq i\leq j\leq\ell\leq n$,
	form a basis of $\operatorname{Sym}^3(V)$.
	
	Multiplication in this commutative algebra induces the linear map
	\begin{equation}\label{eq:cubic-symmetric-map}
		\begin{aligned}
			\sigma:A_3=V^{\otimes3}/J
			&\longrightarrow\operatorname{Sym}^3(V),\\
			\overline{v_1\otimes v_2\otimes v_3}
			&\longmapsto v_1v_2v_3.
		\end{aligned}
	\end{equation}
	The products on the right are taken in $\operatorname{Sym}(V)$.
	This map is well defined because commutative multiplication
	annihilates all Lie commutators, and hence $J$.
	It also annihilates $W$, $a-1$ and $b-1$.
	For independent $u,v$, the elements
	$\sigma(\overline{u^3})=u^3$ and
	$\sigma(\overline{v^3})=v^3$ are linearly independent: extend
	$u,v$ to a basis of $V$ and use the resulting monomial basis
	of $\operatorname{Sym}^3(V)$.

	We divide the proof according to
	\[
	d=\dim_{\mathbb K}\rho(K)
	=\dim_{\mathbb K}\operatorname{span}_{\mathbb K}\{u,v\}.
	\]
	
	\smallskip\noindent
	\emph{Case $d=2$.}
	We first prove that
	\begin{equation}\label{eq:cubic-central-intersection}
		K\cap H=\langle a,b\rangle\cap H.
	\end{equation}
	If an element in~\eqref{eq:cubic-collected} belongs to $G_3$,
	its degree-one component is zero, so $p\mid i$ and $p\mid j$.
	We now examine its degree-two component.
	
	If $p\geq5$, then $x^p=y^p=1$. The degree-two component is
	therefore $\ell(uv-vu)$. Since $u,v$ are independent,
	$uv-vu\neq0$, and hence $p\mid\ell$. It follows that
	$K\cap G_3=\langle a,b\rangle$, proving
	\eqref{eq:cubic-central-intersection} in this case.
	
	If $p=2$, write $i=2i'$ and $j=2j'$. The degree-two components
	of $x^2,y^2,c$ are $u^2,v^2,uv-vu$, respectively. These three
	tensors are linearly independent: after extending $u,v$ to a
	basis of $V$, compare the coefficients of $u^2,v^2,uv$ in the
	associated tensor basis of $V^{\otimes2}$.
	Thus the degree-two equation forces $i',j',\ell$ to be even.
	Since $x^4=y^4=c^2=1$, we again obtain
	$K\cap G_3=\langle a,b\rangle$.
	
	If $p=3$, the power formula gives
	\[
	x^3=1+\overline{u^3},\qquad
	y^3=1+\overline{v^3}.
	\]
	The degree-two equation forces $3\mid\ell$, so
	\[
	K\cap G_3=\langle x^3,y^3,a,b\rangle.
	\]
	Let $z\in K\cap H$. Write
	$z=(x^3)^\alpha(y^3)^\beta a^hb^k$, with exponents taken
	modulo three. Since multiplication in $G_3$ corresponds to
	addition in $A_3$, applying $\sigma$ to $z-1\in W$ gives
	\[
	0=\sigma(z-1)=\alpha u^3+\beta v^3.
	\]
	The independence of $u^3,v^3$ implies $\alpha=\beta=0$.
	Thus $z\in\langle a,b\rangle$, completing the proof of
	\eqref{eq:cubic-central-intersection} for all primes.
	
	Now $|H|=p^2$, whereas $\langle a,b\rangle$ has order at
	most $p^2$. Consequently,
	\[
	H\leq K\quad\Longleftrightarrow\quad H=\langle a,b\rangle.
	\]
	The exact degree-three commutator formulas are
	\[
	\begin{aligned}
		a&=1+\overline{[u,[u,v]_{\mathrm L}]_{\mathrm L}},\\
		b&=1+\overline{[v,[u,v]_{\mathrm L}]_{\mathrm L}}.
	\end{aligned}
	\]
	Lemma~\ref{lem:cubic-plane-criterion} therefore shows that
	$H\leq K$ holds precisely when $u,v$ form a basis of one
	of the spaces $V_i$. This gives condition~\textup{(i)}.
	
	\smallskip\noindent
	\emph{Case $d=1$.}
	We will prove that $|K\cap H|\leq p$, which excludes
	$H\leq K$. After interchanging the generators, we may assume
	$u\neq0$. Choose an integer $q$ such that $\rho(y)=qu$, and
	replace $y$ by $yx^{-q}$. The new pair still generates $K$,
	and the new $y$ lies in $G_2$. Write $y=1+Y$ and recompute
	$c=[x,y]$. Then
	\[
	c=1+\overline{[u,Y_2]_{\mathrm L}}\in G_3,
	\qquad a=b=1.
	\]
	Also $y^p=c^p=1$. The degree-one condition in
	\eqref{eq:cubic-collected} now shows that every element of
	$K\cap G_3$ has the form
	\[
	x^{pi}y^jc^\ell,
	\]
	subject to its degree-two component being zero.
	
	Suppose first that $p\geq5$, so $x^p=1$.
	If $Y_2\neq0$, the degree-two condition $jY_2=0$ forces
	$p\mid j$, and $K\cap G_3=\langle c\rangle$.
	If $Y_2=0$, then $y\in G_3$ and $c=1$, giving
	$K\cap G_3=\langle y\rangle$.
	In both cases $|K\cap H|\leq|K\cap G_3|\leq p$.
	
	Suppose next that $p=3$. The same degree-two calculation gives
	\[
	K\cap G_3=
	\begin{cases}
		\langle x^3,c\rangle,&Y_2\neq0,\\
		\langle x^3,y\rangle,&Y_2=0.
	\end{cases}
	\]
	In either case this is an elementary abelian group of order
	at most $3^2$. The homomorphism
	$z\mapsto\sigma(z-1)$ on this group is nonzero, since
	$\sigma(x^3-1)=u^3\neq0$. Its kernel therefore has order at
	most three. Since $\sigma(W)=0$, the subgroup $K\cap H$ lies
	in this kernel, so $|K\cap H|\leq3$.
	
	Finally, suppose that $p=2$. The elements $x^2,y,c$ lie in
	the elementary abelian group $G_2$, and the degree-two
	condition for $x^{2i}y^jc^\ell$ is
	\begin{equation}\label{eq:cubic-rank-one-two}
		iu^2+jY_2=0,\qquad i,j\in\mathbb F_2.
	\end{equation}
	If $u^2,Y_2$ are independent, this forces $i=j=0$, leaving
	$K\cap G_3=\langle c\rangle$ of order at most two.
	Otherwise, since $u^2\neq0$, we have $Y_2=0$ or $Y_2=u^2$.
	In both cases $[u,Y_2]_{\mathrm L}=0$, so $c=1$.
	The linear map
	\[
	\mathbb F_2^2\longrightarrow V^{\otimes2},\qquad
	(i,j)\longmapsto iu^2+jY_2
	\]
	has rank one, and hence a one-dimensional kernel.
	The group $K\cap G_3$ is the image of this kernel under
	$(i,j)\mapsto x^{2i}y^j$, so it has order at most two.
	This proves $|K\cap H|\leq p$ in all characteristics and
	completes the case $d=1$.
	
	\smallskip\noindent
	\emph{Case $d=0$.}
	Here $x,y\in G_2$. Since $G_2$ is elementary abelian,
	$K$ has order at most $p^2$. Thus $H\leq K$ is equivalent
	to $K=H$, which holds precisely when $x=1+w_1$ and
	$y=1+w_2$ for a basis $w_1,w_2$ of $W$.
	This gives condition~\textup{(ii)} and completes the proof.
\end{proof}

\begin{proof}[Proof of Theorem~1]
	For $t=1$, take $G=H=C_p^2$. Its non-isolated vertices are
	the nonidentity elements, and two of them are adjacent exactly
	when they belong to distinct subgroups of order $p$.
	Thus $\Delta_G(H)$ is a connected complete $(p+1)$-partite
	graph, with each part of size $p-1$.
	
	Now let $t\geq2$ and use the construction above. Define
	\begin{equation}\label{eq:cubic-components}
		\Omega_0=H\setminus\{1\},\qquad
		\Omega_i=\rho^{-1}(V_i\setminus\{0\}),
		\quad 1\leq i\leq m.
	\end{equation}
	Lemma~\ref{lem:cubic-adjacency} shows that every endpoint of
	an edge belongs to one of these sets. Conversely, every element
	of $\Omega_0$ can be completed to a generating pair of $H$.
	For $x\in\Omega_i$, choose a vector in $V_i$ independent of
	$\rho(x)$ and lift it to an element $y\in G$; then $x,y$
	are adjacent. Hence the union of the sets in
	\eqref{eq:cubic-components} is precisely the set of
	non-isolated vertices.
	
	These sets are pairwise disjoint, and
	Lemma~\ref{lem:cubic-adjacency} gives no edges between
	different sets. We describe the graph induced on each set.
	For every one-dimensional subspace $L\leq W$, put
	\[
	P_{0,L}=\{1+w:w\in L\setminus\{0\}\}.
	\]
	These sets partition $\Omega_0$, and two distinct vertices
	of $\Omega_0$ are adjacent if and only if they belong to
	different parts. Similarly, for $1\leq i\leq m$ and every
	one-dimensional subspace $L\leq V_i$, put
	\[
	P_{i,L}=\rho^{-1}(L\setminus\{0\}).
	\]
	These sets partition $\Omega_i$.
	Two distinct vertices of $\Omega_i$ are adjacent if and only
	if their projections are independent, equivalently if they
	belong to different parts of this partition.
	
	A two-dimensional vector space over $\mathbb F_p$ has
	$(p^2-1)/(p-1)=p+1$ one-dimensional subspaces. All the parts
	just defined are nonempty. Thus every $\Omega_i$, including
	$\Omega_0$, induces a complete $(p+1)$-partite graph.
	Such a graph is connected: vertices in different parts are
	adjacent, and two vertices in the same part have a common
	neighbour in any other part. Therefore the sets
	$\Omega_0,\ldots,\Omega_m$ are exactly the connected
	components of $\Delta_G(H)$, and their number is
	$m+1=t$.
\end{proof}

For $t\geq2$, the dimension of $J$ computed above gives
\begin{equation}\label{eq:cubic-order}
	D=\dim_{\mathbb K}A=n+n^2+n^3-2(m-1),\qquad |G|=p^D.
\end{equation}
Each part $P_{0,L}$ has size $p-1$.
Since $\rho$ is onto the $n$-dimensional space $V$, every
fibre of $\rho$ has size $p^{D-n}$. Each line $L\leq V_i$
has $p-1$ nonzero vectors, so
\[
|P_{0,L}|=p-1,\qquad
|P_{i,L}|=(p-1)p^{D-n}\quad(1\leq i\leq m).
\]
Finally, the class of $G$ is at most three by Section~2, and
the exact commutator identity
\[
[1+u_1,[1+u_1,1+v_1]]=1+\overline{a_1}\neq1
\]
shows that it is exactly three. We make no claim that the
orders in~\eqref{eq:cubic-order} are minimal.

\section{Quartic commutators and graph realization}\label{quartic}

In this section we construct a generalized generating graph whose
structure is determined by a prescribed finite graph. This will give
the diameter examples in Section~\ref{condiam}. Fix a prime $p\geq5$ and put
$\mathbb K=\mathbb F_p$. Let $B$ be a finite simple graph on $\{1,\ldots,n\}$,
where $n\geq2$, with no isolated vertices.
Write $E=E(B)$ and $s=|E|$, and fix an edge $e_0\in E$.
Let $V=\mathbb K^n$ have ordered basis $e_1,\ldots,e_n$.

For each edge $e=\{i,j\}$, with $i<j$, define
\[
P_e=\operatorname{span}_{\mathbb K}\{e_i,e_j\},
\qquad z_e=[e_i,e_j]_{\mathrm L}.
\]
The space $P_e$ is the two-dimensional coordinate subspace associated
with the edge $e$. In $V^{\otimes4}$, put
\begin{equation}\label{eq:quartic-tensors}
	\begin{aligned}
		a_e&=[e_i,[e_i,z_e]_{\mathrm L}]_{\mathrm L},\\
		b_e&=[e_j,[e_i,z_e]_{\mathrm L}]_{\mathrm L},\\
		c_e&=[e_j,[e_j,z_e]_{\mathrm L}]_{\mathrm L}.
	\end{aligned}
\end{equation}
To see explicitly that these tensors are independent, fix an edge
$e=\{i,j\}$ and write $u=e_i$, $v=e_j$. Expanding the brackets gives
\[
\begin{aligned}
	a_e&=u^3v-3u^2vu+3uvu^2-vu^3,\\
	b_e&=2uvuv-u^2v^2-2vuvu+v^2u^2,\\
	c_e&=uv^3-3vuv^2+3v^2uv-v^3u.
\end{aligned}
\]
The tensors $e_\alpha e_\beta e_\gamma e_\delta$ form a basis
of $V^{\otimes4}$. Among all the tensors in
\eqref{eq:quartic-tensors}, the basis tensors $e_i^3e_j$,
$e_i^2e_j^2$ and $e_j^3e_i$ occur only in $a_e,b_e,c_e$,
respectively, with coefficients $1,-1,-1$.
Indeed, every term for an edge uses both of its endpoint basis
vectors, so none of these three terms can come from a different
edge. Comparing these coefficients for each $e\in E$ proves
the independence of all $3s$ tensors.

We now apply Section~\ref{trunc} with $r=4$ and
\begin{equation}\label{eq:quartic-relations}
	J=\operatorname{span}_{\mathbb K}
	\{a_e-a_{e_0},\ b_e-b_{e_0},\ c_e-c_{e_0}:
	e\in E\setminus\{e_0\}\}.
\end{equation}
Put $A=T_4(V)/J$ and use an overbar for reduction modulo $J$.
The displayed generators of $J$ are independent: comparing the
coefficients of $a_e,b_e,c_e$ for $e\neq e_0$ in a relation
forces all its coefficients to vanish. The same comparison gives
\[
J\cap\operatorname{span}_{\mathbb K}
\{a_{e_0},b_{e_0},c_{e_0}\}=0.
\]
Thus $\dim_{\mathbb K}J=3(s-1)$, and the space
\[
W=\operatorname{span}_{\mathbb K}
\{\overline{a_{e_0}},\overline{b_{e_0}},\overline{c_{e_0}}\}
\leq A_4
\]
has dimension three. Define
\[
G=1+A,\qquad H=1+W.
\]
By Section~\ref{trunc}, $H\leq Z(G)$ and $H\cong C_p^3$.
Also $G$ has exponent $p$, since $p>4$.
We retain the filtration $G_j=1+A_{\geq j}$ and the surjective
homomorphism $\rho:G\to(V,+)$ from Section~\ref{trunc}. In particular,
$G_j=1$ for $j>4$, and $G_4$ is central and is identified with
the additive group of $A_4$ by $1+Z\mapsto Z$.

\begin{lemma}\label{lem:quartic-plane-criterion}
	Let $u,v\in V$ be linearly independent and put $z=[u,v]_{\mathrm L}$.
	Define
	\begin{equation}\label{eq:quartic-F}
		\begin{aligned}
			F_1(u,v)&=[u,[u,z]_{\mathrm L}]_{\mathrm L},\\
			F_2(u,v)&=[v,[u,z]_{\mathrm L}]_{\mathrm L},\\
			F_3(u,v)&=[v,[v,z]_{\mathrm L}]_{\mathrm L}.
		\end{aligned}
	\end{equation}
	The images of these three tensors modulo $J$ span $W$ if and only if
	$\operatorname{span}_{\mathbb K}\{u,v\}=P_e$ for some $e\in E$.
\end{lemma}

\begin{proof}
	We first show that the span of $F_1(u,v),F_2(u,v),F_3(u,v)$
	depends only on the space $\operatorname{span}_{\mathbb K}\{u,v\}$.
	The Jacobi identity gives
	\begin{equation}\label{eq:quartic-jacobi}
		[u,[v,z]_{\mathrm L}]_{\mathrm L}
		-[v,[u,z]_{\mathrm L}]_{\mathrm L}
		=[[u,v]_{\mathrm L},z]_{\mathrm L}
		=[z,z]_{\mathrm L}=0.
	\end{equation}
	Consider another basis
	\[
	u'=\alpha u+\beta v,\qquad v'=\gamma u+\delta v,
	\qquad \Delta=\alpha\delta-\beta\gamma\neq0.
	\]
	Since $[u',v']_{\mathrm L}=\Delta z$, bilinearity and
	\eqref{eq:quartic-jacobi} give
	\begin{equation}\label{eq:quartic-basis-change}
		\begin{aligned}
			F_1(u',v')&=\Delta\bigl(\alpha^2F_1(u,v)
			+2\alpha\beta F_2(u,v)+\beta^2F_3(u,v)\bigr),\\
			F_2(u',v')&=\Delta\bigl(\alpha\gamma F_1(u,v)
			+(\alpha\delta+\beta\gamma)F_2(u,v)
			+\beta\delta F_3(u,v)\bigr),\\
			F_3(u',v')&=\Delta\bigl(\gamma^2F_1(u,v)
			+2\gamma\delta F_2(u,v)+\delta^2F_3(u,v)\bigr).
		\end{aligned}
	\end{equation}
	Thus the new tensors lie in the span of the old ones.
	Applying the same argument to the inverse change of basis gives
	the reverse inclusion, proving the claimed invariance.
	
	Let $q:V^{\otimes4}\to V^{\otimes4}/J$ be the quotient map, and put
	\[
	S=\operatorname{span}_{\mathbb K}\{a_e,b_e,c_e:e\in E\}.
	\]
	By the definitions of $J$ and $W$,
	\[
	q^{-1}(W)=J+\operatorname{span}_{\mathbb K}
	\{a_{e_0},b_{e_0},c_{e_0}\}=S.
	\]
	Every basis tensor occurring in an element of $S$ involves exactly
	two distinct basis vectors, corresponding to an edge of $B$.
	In particular, its coefficient is zero if it involves three or
	more distinct basis vectors.
	
	Suppose that the images of $F_1(u,v),F_2(u,v),F_3(u,v)$ span $W$.
	Then all three tensors belong to $S$. Write
	\[
	u=\sum_{k=1}^{n}\alpha_k e_k,\qquad
	v=\sum_{k=1}^{n}\beta_k e_k.
	\]
	Since $u,v$ are independent, there are indices $i<j$ such that
	$\alpha_i\beta_j-\alpha_j\beta_i\neq0$.
	The coordinate projection onto
	$\operatorname{span}_{\mathbb K}\{e_i,e_j\}$ therefore restricts
	to an isomorphism on $\operatorname{span}_{\mathbb K}\{u,v\}$.
	We may choose a new basis of this space whose projections are
	$e_i,e_j$, respectively. By the invariance proved above, the
	three corresponding tensors still belong to $S$ and their
	images still span $W$. Relabelling this basis as $u,v$, we have
	\[
	\alpha_i=\beta_j=1,\qquad \alpha_j=\beta_i=0.
	\]
	
	For $k\notin\{i,j\}$, consider the coefficient of
	$e_i e_i e_k e_j$ in
	\[
	F_1(u,v)=u^3v-3u^2vu+3uvu^2-vu^3.
	\]
	The first term contributes $\alpha_k$; the other three
	contributions vanish because $\alpha_j=\beta_i=0$.
	Since $F_1(u,v)\in S$ and the chosen tensor involves three
	distinct basis vectors, this coefficient is zero. Hence
	$\alpha_k=0$.
	Likewise, in
	\[
	F_3(u,v)=uv^3-3vuv^2+3v^2uv-v^3u,
	\]
	the coefficient of $e_j e_j e_k e_i$ is $-\beta_k$:
	only the last term contributes, since $\alpha_j=\beta_i=0$.
	It too must vanish, so $\beta_k=0$.
	This holds for every $k\notin\{i,j\}$, giving $u=e_i$ and
	$v=e_j$ for the normalized basis.
	
	The pair $\{i,j\}$ must be an edge of $B$. Otherwise every
	element of $S$ has coefficient zero on $e_i^3e_j$, whereas
	$F_1(e_i,e_j)$ has coefficient one there. This contradicts
	$F_1(e_i,e_j)\in S$.
	Thus $\operatorname{span}_{\mathbb K}\{u,v\}=P_e$ for an edge $e$.
	
	Conversely, suppose that $u,v$ form a basis of $P_e$, where
	$e=\{i,j\}$ and $i<j$. For the basis $e_i,e_j$, the three
	tensors in~\eqref{eq:quartic-F} are exactly $a_e,b_e,c_e$.
	Their images span $W$ by~\eqref{eq:quartic-relations}.
	The invariance under change of basis gives the same conclusion
	for $u,v$.
\end{proof}

The next lemma shows why three independent central directions are
used in the quartic construction: a pair with dependent projections
under $\rho$ cannot generate a subgroup containing $H$.

\begin{lemma}\label{lem:quartic-adjacency}
	For distinct $x,y\in G$, one has $H\leq\langle x,y\rangle$ if
	and only if $\rho(x),\rho(y)$ form a basis of $P_e$ for some $e\in E$.
\end{lemma}

\begin{proof}
	Put $K=\langle x,y\rangle$, $u=\rho(x)$ and $v=\rho(y)$, and define
	\[
	\begin{gathered}
		c=[x,y],\qquad a=[x,c],\qquad b=[y,c],\\
		f=[x,a],\qquad g=[y,a],\qquad h=[y,b].
	\end{gathered}
	\]
	Here $c\in G_2$, $a,b\in G_3$ and $f,g,h\in G_4$, so $f,g,h$
	are central. All these elements have order dividing $p$.
	The exact degree-four commutator formula from Section~\ref{trunc} and
	the identity~\eqref{eq:quartic-jacobi} give
	\[
	[x,b]=[y,a]=g.
	\]
	Indeed, both commutators belong to $G_4$, and their degree-four
	terms are the images of
	$[u,[v,[u,v]_{\mathrm L}]_{\mathrm L}]_{\mathrm L}$ and
	$[v,[u,[u,v]_{\mathrm L}]_{\mathrm L}]_{\mathrm L}$,
	which are equal. No higher-degree terms occur in $A$.
	
	Let $N=\langle c,a,b,f,g,h\rangle$.
	This subgroup is abelian: the commutators $[c,a]$ and $[c,b]$
	lie in $G_5=1$, the commutator $[a,b]$ lies in $G_6=1$,
	and $f,g,h$ are central.
	Using the convention $[r,s]=rsr^{-1}s^{-1}$, the identity
	$rsr^{-1}=[r,s]s$ gives
	\[
	\begin{aligned}
		xcx^{-1}&=ac,&\qquad ycy^{-1}&=bc,\\
		xax^{-1}&=fa,&       yay^{-1}&=ga,\\
		xbx^{-1}&=gb,&       yby^{-1}&=hb.
	\end{aligned}
	\]
	Conjugation by $x,y$ fixes $f,g,h$, so these identities show
	that $N$ is normal in $K$.
	Since $K/N$ is abelian, every element of $K$ has an expression
	\begin{equation}\label{eq:quartic-collected}
		x^{\lambda_1}y^{\lambda_2}c^{\lambda_3}
		a^{\lambda_4}b^{\lambda_5}f^{\lambda_6}
		g^{\lambda_7}h^{\lambda_8},
	\end{equation}
	where each exponent is taken in $\{0,\ldots,p-1\}$.
	We divide the proof according to
	$d=\dim_{\mathbb K}\operatorname{span}_{\mathbb K}\{u,v\}$.
	
	\smallskip\noindent
	\emph{Case $d=2$.}
	Consider an element of $K\cap G_4$ written as in
	\eqref{eq:quartic-collected}. Its degree-one component is
	$\lambda_1u+\lambda_2v$, so independence gives
	$\lambda_1=\lambda_2=0$.
	Its degree-two component is then
	$\lambda_3(uv-vu)$. Since $uv-vu\neq0$, this forces
	$\lambda_3=0$.
	Next, its degree-three component is
	\[
	\lambda_4[u,[u,v]_{\mathrm L}]_{\mathrm L}
	+\lambda_5[v,[u,v]_{\mathrm L}]_{\mathrm L}.
	\]
	The two displayed tensors are independent. Indeed, extend $u,v$
	to a basis of $V$ and expand them as
	\[
	u^2v-2uvu+vu^2,\qquad 2vuv-v^2u-uv^2.
	\]
	Comparing the coefficients of $u^2v$ and $v^2u$ gives
	$\lambda_4=\lambda_5=0$.
	These degree-one, degree-two and degree-three calculations are
	unaffected by $J$, which lies entirely in degree four.
	It follows that
	\begin{equation}\label{eq:quartic-top-intersection}
		K\cap G_4=\langle f,g,h\rangle.
	\end{equation}
	The exact degree-four formulas are
	\[
	f=1+\overline{F_1(u,v)},\qquad
	g=1+\overline{F_2(u,v)},\qquad
	h=1+\overline{F_3(u,v)}.
	\]
	Since $|H|=p^3$ and $\langle f,g,h\rangle$ is elementary
	abelian of order at most $p^3$, we obtain
	\[
	H\leq K\quad\Longleftrightarrow\quad
	H=\langle f,g,h\rangle.
	\]
	Under the additive identification $G_4\cong A_4$, this is
	equivalent to the images of $F_1(u,v),F_2(u,v),$ $F_3(u,v)$
	spanning $W$. Apply Lemma~\ref{lem:quartic-plane-criterion}.
	
	\smallskip\noindent
	\emph{Case $d=1$.}
	After interchanging the generators, assume $u\neq0$.
	Choose an integer $q$ representing the scalar such that
	$\rho(y)=q\rho(x)$, and replace $y$ by $yx^{-q}$.
	The subgroup generated is unchanged, and the new generator
	lies in $G_2$, since
	\[
	\rho(yx^{-q})=\rho(y)-q\rho(x)=0,
	\qquad \ker\rho=G_2.
	\]
	Using this new pair to define the commutators, we now have
	$c\in G_3$, $a\in G_4$, $b=1$ and $f=g=h=1$.
	The expression~\eqref{eq:quartic-collected} reduces to
	\[
	x^{\lambda_1}y^{\lambda_2}c^{\lambda_3}a^{\lambda_4}.
	\]
	Membership in $G_4$ forces $\lambda_1=0$ by the degree-one
	condition. Hence, for $L=\langle y,c,a\rangle$,
	\[
	K\cap G_4=L\cap G_4.
	\]
	The group $L$ is abelian because $y\in G_2$, $c\in G_3$
	and $a\in G_4$. It has exponent dividing $p$ and is generated
	by at most three elements, so $|L|\leq p^3$.
	If $y\notin G_4$, the natural map $L\to G/G_4$ has a nontrivial
	image, of order at least $p$. Its kernel is $L\cap G_4$, whence
	\[
	|K\cap G_4|=|L\cap G_4|\leq |L|/p\leq p^2.
	\]
	If $y\in G_4$, then $y$ is central, so $c=a=1$ and
	$K\cap G_4=\langle y\rangle$ has order at most $p$.
	In both cases $K\cap G_4$ is too small to contain $H$.
	
	\smallskip\noindent
	\emph{Case $d=0$.}
	Here $x,y\in G_2$, so $c=[x,y]\in G_4$ is central and
	$a=b=f=g=h=1$. Thus every element of $K$ has the form
	$x^iy^jc^k$, with exponents taken modulo $p$, and $|K|\leq p^3$.
	If at least one of $x,y$ lies outside $G_4$, the image of
	$K\to G/G_4$ is nontrivial and therefore
	$|K\cap G_4|\leq |K|/p\leq p^2$.
	If both lie in $G_4$, then they commute and $|K|\leq p^2$.
	Again $K$ cannot contain $H$, completing the proof.
\end{proof}

The graph appearing in the next theorem is obtained from $B$
in two steps. First, we construct a graph $B_p$ as follows.

For each edge $e=\{i,j\}\in E(B)$, let $Q_e$ be a set of
$p-1$ new vertices, with the sets $Q_e$ pairwise disjoint.
The vertex set of $B_p$ is
\[
V(B_p)=V(B)\sqcup\bigsqcup_{e\in E(B)}Q_e.
\]
Two distinct vertices of $B_p$ are adjacent if and only if
they both belong to $\{i,j\}\cup Q_e$ for some edge
$e=\{i,j\}$ of $B$.
Thus each edge of $B$ is enlarged to a clique on $p+1$
vertices, and the cliques associated with distinct edges
intersect precisely at their common endpoints.

For a finite simple graph $Q$ and a positive integer $M$, define
$Q^{[M]}$ to be the graph on
$V(Q)\times\{1,\ldots,M\}$ in which
\[
(v,a)\sim(w,b)\quad\Longleftrightarrow\quad
v\sim w\text{ in }Q.
\]
Thus $Q^{[M]}$ is obtained from $Q$ by replacing each vertex
with an independent set of $M$ vertices. The sets corresponding
to two adjacent vertices of $Q$ are joined by all possible
edges, whereas there are no edges between sets corresponding
to nonadjacent vertices.

\begin{theorem}\label{thm:quartic-realization}
	Let $p\geq5$ be a prime, and let $B$ be a finite simple graph
	on $n$ vertices with $s\geq1$ edges and no isolated vertices.
	There exist a finite $p$-group $G$ of exponent $p$ and
	nilpotency class four, and a central subgroup $H\cong C_p^3$,
	such that
	\[
	\Delta_G(H)\cong B_p^{[M]},
	\]
	where
	\begin{equation}\label{eq:quartic-parameters}
		|G|=p^D,\qquad
		D=n+n^2+n^3+n^4-3(s-1),\qquad
		M=(p-1)p^{D-n}.
	\end{equation}
\end{theorem}

\begin{proof}
	Use the group $G$ and subgroup $H$ constructed above.
	By Lemma~\ref{lem:quartic-adjacency}, every non-isolated vertex
	$x$ has $\rho(x)\neq0$ in some $P_e$.
	Conversely, if $\rho(x)$ is a nonzero vector in $P_e$, choose
	a vector of $P_e$ independent of $\rho(x)$ and lift it to
	$y\in G$. Then $x,y$ are adjacent.
	Thus the set of non-isolated vertices is exactly
	\[
	\Omega=\rho^{-1}\!\left(
	\bigcup_{e\in E}(P_e\setminus\{0\})\right).
	\]
	
	Let $\mathcal P$ be the set of one-dimensional subspaces
	$L\leq V$ that are contained in at least one $P_e$.
	For each $L\in\mathcal P$, put
	\[
	F_L=\rho^{-1}(L\setminus\{0\}).
	\]
	These sets partition $\Omega$.
	There are no edges within $F_L$, since any two projections
	in $L$ are dependent.
	For distinct $L,L'\in\mathcal P$, every vertex of $F_L$ is
	adjacent to every vertex of $F_{L'}$ if $L,L'$ are contained
	in a common $P_e$, and there are no edges between the two
	sets otherwise. Indeed, two nonzero vectors from distinct
	lines are independent, and they form a basis of $P_e$ exactly
	when their lines are both contained in $P_e$.
	It remains to identify the resulting graph on $\mathcal P$.
	
	Each plane $P_e$, for $e=\{i,j\}$ with $i<j$, contains $p+1$
	one-dimensional subspaces. They are
	\[
	\mathbb K e_i,\qquad \mathbb K e_j,\qquad
	\mathbb K(e_i+\lambda e_j)\quad(\lambda\in\mathbb K^\times).
	\]
	Here $\mathbb K^\times$ denotes the set of nonzero elements
	of $\mathbb K$.
	Each of the last $p-1$ lines belongs to no other edge plane:
	its nonzero vectors have nonzero coordinates at both $i$ and
	$j$, so any coordinate plane containing it must use both
	of these indices.
	The coordinate line $\mathbb K e_i$ belongs precisely to the
	edge planes associated with edges incident with vertex $i$.
	Since $B$ has no isolated vertices, every coordinate line
	$\mathbb K e_i$ occurs in $\mathcal P$.
	Consequently, identifying vertex $i$ of $B$ with $\mathbb K e_i$
	and the vertices in $Q_e$ with the other $p-1$ lines of $P_e$
	identifies the graph on $\mathcal P$ with $B_p$.
	
	The $3(s-1)$ independent relations defining $J$ give
	\[
	\dim_{\mathbb K}A=n+n^2+n^3+n^4-3(s-1)=D,
	\]
	so $|G|=p^D$.
	Since $\rho$ is onto the $n$-dimensional space $V$, each
	fibre of $\rho$ has size $p^{D-n}$.
	Every line $L$ has $p-1$ nonzero vectors, and hence
	\[
	|F_L|=(p-1)p^{D-n}=M
	\]
	for every $L\in\mathcal P$.
	The partition into the independent sets $F_L$, together with
	the adjacency description above, now gives
	$\Delta_G(H)\cong B_p^{[M]}$.
	
	The group has exponent $p$ and class at most four by Section~\ref{trunc}.
	For $e_0=\{i,j\}$ with $i<j$, the exact commutator formula gives
	\[
	[1+e_i,[1+e_i,[1+e_i,1+e_j]]]
	=1+\overline{a_{e_0}}\neq1.
	\]
	Thus its class is exactly four, completing the proof.
\end{proof}

\section{Connected diameters}\label{condiam}

We now prove Theorem~2 by applying the graph realization theorem
of Section~\ref{quartic} to paths. We first determine how distances change
under the independent-set expansion used there.
For vertices $u,v$ in the same connected component of a graph $Q$,
write $\operatorname{dist}_Q(u,v)$ for the minimum number of edges
in a path joining them. If $Q$ is connected, its diameter is the
maximum of these distances.

Recall that $Q^{[M]}$ has vertex set
$V(Q)\times\{1,\ldots,M\}$, with $(u,a)$ adjacent to $(v,b)$
exactly when $u$ is adjacent to $v$ in $Q$.
We call $\{u\}\times\{1,\ldots,M\}$ the fibre above $u$.

\begin{lemma}
	Let $Q$ be a finite simple graph on a nonempty vertex set,
	with no isolated vertices, and let $M\geq1$ be an integer.
	For distinct vertices $u,v$ in the same connected component of $Q$,
	and any $a,b\in\{1,\ldots,M\}$, one has
	\begin{equation}\label{eq:distinct-fibre-distance}
		\operatorname{dist}_{Q^{[M]}}\bigl((u,a),(v,b)\bigr)
		=\operatorname{dist}_Q(u,v).
	\end{equation}
	For distinct vertices in the same fibre, one has
	\begin{equation}\label{eq:same-fibre-distance}
		\operatorname{dist}_{Q^{[M]}}\bigl((u,a),(u,b)\bigr)=2
		\qquad(a\neq b).
	\end{equation}
	The fibres above each connected component of $Q$ form exactly
	one connected component of $Q^{[M]}$.
	In particular, if $Q$ is connected and $M\geq2$, then
	\begin{equation}\label{eq:expanded-diameter}
		\operatorname{diam}(Q^{[M]})
		=\max\{2,\operatorname{diam}(Q)\}.
	\end{equation}
\end{lemma}

\begin{proof}
	The projection $(u,a)\mapsto u$ sends each edge of $Q^{[M]}$
	to an edge of $Q$. Consequently, a path of length $r$ between
	$(u,a)$ and $(v,b)$ projects to a walk of length $r$ from $u$
	to $v$. This gives
	\[
	\operatorname{dist}_Q(u,v)
	\leq\operatorname{dist}_{Q^{[M]}}\bigl((u,a),(v,b)\bigr).
	\]
	Conversely, take a shortest path
	$u=u_0,u_1,\ldots,u_r=v$ in $Q$.
	Choose any vertex in the fibre above each intermediate $u_i$,
	and choose the prescribed endpoints $(u,a)$ and $(v,b)$.
	Consecutive chosen vertices are adjacent, giving a path of
	length $r$ in $Q^{[M]}$. This proves
	\eqref{eq:distinct-fibre-distance}.
	
	Two distinct vertices of the same fibre are not adjacent.
	Since $Q$ has no isolated vertices, $u$ has a neighbour $w$.
	Any vertex above $w$ is a common neighbour of $(u,a)$ and
	$(u,b)$, proving~\eqref{eq:same-fibre-distance}.
	
	These formulas show that the fibres above a connected component
	of $Q$ form a connected subgraph. Fibres above different components
	cannot be joined by a path, since its projection would give a
	walk between those components in $Q$.
	Finally, when $Q$ is connected and $M\geq2$, distances between
	different fibres attain $\operatorname{diam}(Q)$, and distances
	between distinct vertices of a single fibre attain two.
	Taking the maximum proves~\eqref{eq:expanded-diameter}.
\end{proof}

Fix a prime $p\geq5$ and an integer $d\geq2$.
Let $B=P_{d+1}$ be the path with vertices
$w_0,w_1,\ldots,w_d$ and edges
$\{w_{i-1},w_i\}$ for $1\leq i\leq d$.
In the graph $B_p$ of Section~\ref{quartic}, denote by $C_i$ the clique
on $p+1$ vertices obtained from the edge $\{w_{i-1},w_i\}$.
Successive cliques $C_i,C_{i+1}$ share exactly the vertex $w_i$;
cliques whose indices differ by at least two are disjoint.
Every edge of $B_p$ belongs to one of these cliques.

For $1\leq i\leq d-1$, removing $w_i$ separates $w_0$ from
$w_d$. Thus any path from $w_0$ to $w_d$ must contain all
$d-1$ distinct vertices $w_1,\ldots,w_{d-1}$, and has length
at least $d$. The original path $w_0,w_1,\ldots,w_d$ is still
present in $B_p$, so
\[
\operatorname{dist}_{B_p}(w_0,w_d)=d.
\]
To obtain the matching upper bound, take arbitrary vertices
$x,y$ of $B_p$. If they belong to the same clique, their
distance is at most one. Otherwise, after interchanging them
if necessary, take $x\in C_i$ and $y\in C_j$ with $i<j$.
Join $x$ to $w_i$ in at most one edge, follow the coordinate
path from $w_i$ to $w_{j-1}$, and then join $w_{j-1}$ to $y$
in at most one edge. The resulting walk has length at most
\[
1+(j-i-1)+1=j-i+1\leq d.
\]
It follows that
\begin{equation}\label{eq:clique-chain-diameter}
	\operatorname{diam}(B_p)=d.
\end{equation}

\begin{proof}[Proof of Theorem~\ref{thm:diam}]
	Fix $p\geq5$ and a desired diameter $d\geq1$.
	For $d=1$, take $G=H=C_p$.
	Every pair of distinct elements contains a nonidentity element,
	which generates $C_p$. Hence $\Delta_G(H)$ is the complete
	graph on $p$ vertices and has diameter one.
	
	For $d\geq2$, apply Theorem~\ref{thm:quartic-realization} to $B=P_{d+1}$.
	It gives a finite $p$-group $G$ of class four and a central
	subgroup $H\cong C_p^3$ such that
	\[
	\Delta_G(H)\cong B_p^{[M]},\qquad
	M=(p-1)p^{D-n}.
	\]
	Here $p^{D-n}=|\ker\rho|\geq1$, so $M\geq p-1\geq4$.
	The graph $B_p$ is connected, and so is its expansion.
	Equations~\eqref{eq:expanded-diameter} and
	\eqref{eq:clique-chain-diameter} now give
	\[
	\operatorname{diam}\bigl(\Delta_G(H)\bigr)
	=\max\{2,d\}=d.
	\]
	This proves the theorem.
\end{proof}

The realization theorem also preserves the original graph and
its distances, as the following consequence makes explicit.

\begin{corollary}\label{cor:isometric-realization}
	Let $p\geq5$ be a prime, and let $B$ be a finite simple graph
	on at least two vertices, with no isolated vertices.
	There exist a finite $p$-group $G$ of exponent $p$ and class four,
	a central subgroup $H\cong C_p^3$, and an embedding of $B$ as an
	induced subgraph of $\Delta_G(H)$ that preserves distances
	between vertices in the same connected component of $B$.
\end{corollary}

\begin{proof}
	Use the isomorphism $\Delta_G(H)\cong B_p^{[M]}$ from Theorem~\ref{thm:quartic-realization}.
	For each original vertex $v\in V(B)$, choose the vertex $(v,1)$
	in its fibre, and denote the corresponding vertex of
	$\Delta_G(H)$ by $\iota(v)$.
	The original vertices induce precisely $B$ inside $B_p$,
	and the expansion preserves adjacency between distinct fibres.
	Thus $\iota$ realizes $B$ as an induced subgraph.
	
	Let $u,v$ lie in the same connected component of $B$.
	Every path in $B$ is also a path in $B_p$, so
	\[
	\operatorname{dist}_{B_p}(u,v)\leq\operatorname{dist}_B(u,v).
	\]
	Conversely, consider a path in $B_p$ from $u$ to $v$ and list
	the original vertices encountered along it, in order.
	Between two successive original vertices, either there is a
	single original edge, or all the intervening new vertices
	belong to one set $Q_e$: new vertices belonging to different
	such sets are not adjacent. In the latter case the two
	original vertices are endpoints of $e$, since the vertices
	of $Q_e$ have no neighbours outside its designated clique.
	Replace that portion by the original edge if its endpoints
	differ, or delete it if they coincide.
	This gives a walk in $B$ no longer than the original path.
	Therefore
	\[
	\operatorname{dist}_B(u,v)\leq\operatorname{dist}_{B_p}(u,v),
	\]
	and the two distances are equal.
	For $u\neq v$, equation~\eqref{eq:distinct-fibre-distance}
	then gives
	\[
	\operatorname{dist}_{\Delta_G(H)}\bigl(\iota(u),\iota(v)\bigr)
	=\operatorname{dist}_{B_p}(u,v)
	=\operatorname{dist}_B(u,v).
	\]
	The equality is immediate when $u=v$.
\end{proof}

\section{Examples and scope}

We give two instances of the constructions to illustrate both
the group orders and the resulting graphs.
All the graph descriptions below follow from the preceding
proofs and do not require enumeration of the group elements.

\paragraph{Three connected components.}
Let $p$ be any prime and take $t=3$ in the cubic construction.
Then $m=t-1=2$ and $n=2m=4$, so
\[
\dim_{\mathbb K}A
=n+n^2+n^3-2(m-1)
=4+16+64-2=82.
\]
The resulting group has order $p^{82}$ and class three, and
$H\cong C_p^2$ is central.
The graph $\Delta_G(H)$ has exactly three components, each
complete $(p+1)$-partite.
The component $H\setminus\{1\}$ has parts of size $p-1$.
Each of the other two components has parts of size
\[
(p-1)p^{82-4}=(p-1)p^{78}.
\]
These two components correspond to the two coordinate planes
$V_1,V_2$ used in the construction.

\paragraph{Connected diameter five.}
Let $p\geq5$ and take $B=P_6$, the path on six vertices with
five edges. In the quartic construction, $n=6$ and $s=5$, giving
\[
\begin{aligned}
	D&=n+n^2+n^3+n^4-3(s-1)\\
	&=6+36+216+1296-12=1542,\\
	M&=(p-1)p^{D-n}=(p-1)p^{1536}.
\end{aligned}
\]
Thus $|G|=p^{1542}$, the group has exponent $p$ and class four,
and $H\cong C_p^3$ is central.
The graph $B_p$ is a chain of five cliques on $p+1$ vertices,
successive cliques sharing one original vertex.
It has $6+5(p-1)=5p+1$ vertices.
Replacing each of these vertices by an independent set of
size $M$ gives the connected graph $\Delta_G(H)$, of diameter
five. In particular, its number of vertices is
$(5p+1)(p-1)p^{1536}$.

\paragraph{Range of the results.}
Table~\ref{tab:scope} records the assumptions and conclusions
of the two constructions.

\begin{table}[htbp]
	\centering
	\small
	\begin{tabularx}{\textwidth}{@{}lccX@{}}
		\toprule
		Construction & Prime range & $H$ & Resulting graph\\
		\midrule
		Cubic & All primes & $C_p^2$
		& $t\geq2$ complete multipartite components\\
		Quartic, $B=P_{d+1}$ & $p\geq5$ & $C_p^3$
		& Connected, with diameter $d\geq2$\\
		Quartic, general $B$ & $p\geq5$ & $C_p^3$
		& The graph $B_p^{[M]}$ of Section~4\\
		\bottomrule
	\end{tabularx}
	\caption{The constructions and their scope. The cases $t=1$ and
		$d=1$ use $G=H=C_p^2$ and $G=H=C_p$, respectively.}
	\label{tab:scope}
\end{table}

Theorem~\ref{thm:components} answers \cite[Question~4.3]{Lucchini} for every
fixed prime $p$: every positive number of connected components
can occur. Theorem~\ref{thm:diam} answers \cite[Question~5.1]{Lucchini}
and also allows the prime to be prescribed arbitrarily among
those satisfying $p\geq5$.
The present quartic argument does not establish arbitrary
connected diameters when the prime is fixed at $2$ or $3$.

The formulas in Sections~\ref{cubic} and~\ref{quartic} give the exact orders of the
groups constructed here. They provide upper bounds for the
orders needed to realize the prescribed graphs; no minimality
is asserted. Corollary~\ref{cor:isometric-realization} records
the further conclusion that arbitrary finite graphs without
isolated vertices, on nonempty vertex sets, can be embedded
with their adjacency and componentwise distances preserved.

\section*{Declaration on the use of generative AI}

ChatGPT (GPT-6.2) assisted with mathematical exploration, derivation, implementation, checking and drafting. All AI-generated material was subsequently reviewed, verified, and revised by the authors, who take full responsibility for the correctness and content of the paper.

\end{document}